\documentclass[11pt,reqno]{amsart}
\usepackage{amscd,amsmath,amsopn,amssymb,amsthm,multicol}
\usepackage{tikz,subdepth,anysize,verbatim,ifthen,xargs,colortbl,float}
\usepackage{longtable,mathtools,hyperref,chemarrow}
\usepackage[english]{babel}\usetikzlibrary{positioning}
\everymath=\expandafter{\the\everymath\displaystyle}

\theoremstyle{plain}
\newtheorem{theorem}{Theorem}
\newtheorem{prop}{Proposition}

\theoremstyle{definition}

\newtheorem{remark}{Remark}

\newcommand\1{{\mathbf1}}

\newcommand\com[1]{}

\newcommand\g{{\mathfrak g}}
\newcommand\h{\mathfrak{h}}

\newcommand\op[1]{\mathop{\rm #1}\nolimits}
\newcommand\p{\partial}

\newcommand\R{{\mathbb R}}
\newcommand\s{{\mathfrak s}}

\begin{document}

\title{Homogeneous three-dimensional conformal structures}

\author{Boris Kruglikov}
\address{Department of Mathematics and Statistics, UiT the Arctic University of Norway, Troms\o\ 9037, Norway.
\ E-mail: {\tt boris.kruglikov@uit.no}. }

 \begin{abstract}
We classify locally homogeneous conformal structures over reals in three dimensions.
 \end{abstract}

\maketitle

\section{Formulation of the Problem and the Results}\label{S1}

The classification of real three-dimensional Lie algebras $\g$ (and their corresponding simply connected Lie groups $G$) 
is a classical result by Luigi Bianchi from 1898 \cite{Bi}. 

For connected and simply connected 3-dimensional Lie groups $G$, 
the geometry of left-invariant Riemannian metrics is by now well-established. 
While a crucial part of this work is the classification of non-degenerate quadrics $g\in S^2\g^*$ 
on a three-dimensional Lie algebra $\g$ up to $\op{Aut}(\g)$, or infinitesimally up to $\mathfrak{der}(\g)$,
some metric Lie algebras $(\g,g)$ may still be equivalent, for instance being flat.

To our knowledge, this work was first completed by Georgiy Ionovich Kruchkovich in 1954 \cite{Krch}
(with a correction thanks to Ivan Petrovich Egorov). In the terminology of that time, Riemannian metrics also included those of
pseudo-Riemannian signature (that nowadays is a bit confusing), so his classification in 3D 
encompasses both metrics of Riemannian and Lorentzian signature.

Since the publication was in Russian, it was not very known 
in Western mathematics, in particular Milnor \cite{Mi} derived a list of Riemannian metrics on 3-dimensional unimodular Lie algebras and studied their properties without citing \cite{Krch}. 
Furthermore, several papers were published towards classification of 
homogeneous Riemannian and Lorentzian metrics in dimension three, see \cite{Ca,HL1,BC,HL2,CFZ}.

In this note we classify homogeneous conformal structures in 3D. While the main focus is on
locally homogeneous spaces, the results of \cite{CFZ} allow to extend it to globally homogeneous spaces.
Below we formulate a local version, indicating the Lie algebra $\g$ through its structure relations
$[e_i,e_j]=c_{ij}^ke_k$ in a basis $\{e_k\}$, which are equivalent to the Maurer-Cartan equations 
$d\theta^k=-\frac12c_{ij}^k\theta^i\wedge\theta^j$ for the dual basis $\theta^k$. 
A metric has the form $g=g_{ij}\theta^i\theta^j$ and we will identify
conformal structures that differ by overall sign: $g\sim\lambda g$ $\forall\lambda\in\R_\times$.

The dimension gap for conformal symmetry algebras from 10 to 4 below is due to \cite{KT}.

 \begin{theorem}\label{Th1}
A homogeneous conformal 3D manifold can have symmetry algebra $\s$ of dimensions 10, 4 or 3,
and it has local realization as a left-invariant metric on a Lie group $G$ or as $g\in S^2\g^*$ for $\g=\op{Lie}(G)$.

The case $\dim\s=10$ corresponds to (locally) unique conformally flat model in each signature $\R^3\vee\R^{2,1}$.

The following are all possible cases corresponding to $\dim\s=4$:

 \begin{table}[h!]
\centering
 \begin{tabular}{c|c|c|c} 
 \hline
$\g$ & {\rm Structure relations} & {\rm Metric representative} $g$ & {\rm Parameters} \\ [0.4ex] 
 \hline\hline\vphantom{$\frac{b}c$}
$\mathfrak{so}(3)$ & $[e_1,e_2]=e_3,[e_1,e_3]=-e_2,[e_2,e_3]=e_1$ & $(\theta^1)^2+(\theta^2)^2+\lambda(\theta^3)^2$ &
$\lambda\neq0,1$ \\[0.5ex] 

$\mathfrak{sl}(2)$ & $[e_1,e_2]=e_2,[e_1,e_3]=-e_3,[e_2,e_3]=e_1$ & $(\theta^1)^2+2\theta^2\theta^3+
\lambda(\theta^2-\theta^3)^2$ & $\lambda\neq0,\tfrac12$ \\[0.5ex] 
& & $(\theta^1)^2+2\lambda\theta^2\theta^3$ & $\lambda\neq0,1$ \\[0.5ex] 
& & $(\theta^1)^2+2\theta^2\theta^3+\epsilon(\theta^3)^2$ & $\epsilon=\pm1$ \\[0.5ex] 

$\mathfrak{heis}(3)$ & $[e_1,e_2]=e_3$ & $\epsilon_1(\theta^1)^2+\epsilon_2(\theta^2)^2+(\theta^3)^2$ &
$\epsilon_i=\pm1$ \\[0.5ex] 
 \hline
 \end{tabular}
 \end{table}
 
\noindent
and $\s=\g\oplus\R$ for $\g=\mathfrak{so}(3)\vee\mathfrak{sl}(2)$, while 
$\s=\R\ltimes\g=\s_0\oplus\s_1\oplus\s_2$ for $\g=\mathfrak{heis}(3)=\s_1\oplus\s_2$ with the action of $\R=\s_0$ on 
$\s_1=\R^2$ via a (para)complex structure $J$, $J^2=\pm\1$, inducing the trivial action on $\s_2=\R$.

For $\dim\s=3$ we have $\s=\g$ and the cases are the following:
 \begin{table}[h!]
 \hspace*{-6pt}\begin{tabular}{c|c|c|c} 
 \hline
$\g$ & {\rm Structure relations} & {\rm Metric representative} $g$ & {\rm Parameters} \\ [0.4ex] 
 \hline\hline\vphantom{$\frac{b}c$}
$\mathfrak{so}(3)$ & $[e_1,e_2]=e_3,[e_1,e_3]=-e_2,[e_2,e_3]=e_1$ & $\lambda_1(\theta^1)^2+\lambda_2(\theta^2)^2+(\theta^3)^2$ &
$\lambda_1\neq\lambda_2\neq0,1$ \\[0.5ex] 

$\mathfrak{sl}(2)$ & $[e_1,e_2]=e_2,[e_1,e_3]=-e_3,[e_2,e_3]=e_1$ & $(\theta^1)^2+2\lambda_1\theta^2\theta^3+
\lambda_2(\theta^2)^2+\lambda_2(\theta^3)^2$ & $\lambda_1-1\neq\pm\lambda_2\neq0$ \\[0.5ex] 
& & $(\theta^1)^2+2\lambda\theta^2\theta^3+\epsilon(\theta^3)^2$ & $\lambda\neq1$, $\epsilon=\pm1$ \\[0.5ex] 
& & $(\theta^1)^2+2\theta^1\theta^2+2\theta^2\theta^3$ &  \\[0.5ex] 

$\mathfrak{ell}(\mu)$ & $[e_1,e_2]=\mu e_2+e_3,[e_1,e_3]=\mu e_3-e_2$ & 
$(\theta^1)^2+\epsilon(\theta^2)^2+\lambda(\theta^3)^2$ & $\epsilon=\pm1$, $\lambda\neq0,\epsilon$ \\[0.5ex] 
& & $2\theta^1\theta^2+(\theta^3)^2$ & \\[0.5ex] 

$\mathfrak{hyp}(\mu)$ & $[e_1,e_2]=e_2,[e_1,e_3]=\mu e_3$ \ $(\mu\neq0,1)$ & 
$(\theta^1)^2+\epsilon_1(\theta^2)^2+2\lambda\theta^2\theta^3+\epsilon_2(\theta^3)^2$ & $\epsilon_i=\pm1$, $\lambda^2\neq\epsilon_1\epsilon_2$ \\[0.5ex] 
& & $(\theta^1)^2+\epsilon(\theta^2)^2+2\theta^2\theta^3$ & $\epsilon=\pm1$, $\mu\neq0,1,3$\\[0.5ex] 
& & $2\theta^1\theta^3+(\theta^2+\lambda\theta^3)^2$ & $\lambda\neq0$\\[0.5ex] 

$\mathfrak{par}$ & $[e_1,e_2]=e_2,[e_1,e_3]=e_2+e_3$ & 
$(\theta^1)^2+\epsilon(\theta^2)^2+2\lambda(\theta^3)^2$ & $\epsilon=\pm1$, $\lambda\neq0$ \\[0.5ex] 
& & $(\theta^1)^2+2\epsilon\theta^2\theta^3$ & $\epsilon=\pm1$\\[0.5ex] 
& & $(\theta^2)^2+2\epsilon\theta^1\theta^3$ & $\epsilon=\pm1$\\[0.5ex] 
 \hline
 \end{tabular}
 \end{table}
 \end{theorem}

A residual discrete freedom can reduce domains for few parameters, but  
we do not indicate these finer normal forms to keep tables of moderate size. 
One may notice that these tables are shorter than the tables for metric 3D Lie algebras \cite{Ca,HL1,BC,HL2,CFZ},
which is due to a more robust conformal equivalence. 

In our classification we will not distinguish between the conformal structures $[\pm g]$, so the
Riemannian signature is both $(3,0)$ and $(0,3)$ and the Lorentzian signature is both $(1,2)$ and $(2,1)$.
We choose overall sign upon convenience.

All computations of this paper are detailed in maple supplementary files to the arXiv submission, therefore
we'll be brief on tedious verifications.

 \begin{remark}\label{Rk1}
For $\mathfrak{sl}(2)$ it is sometimes convenient to have the data in the basis, where the Killing form 
$B=(\theta^1)^2+(\theta^2)^2-(\theta^3)^2$ is diagonal:
$[e_1,e_2]=e_3$, $[e_1,e_3]=e_2$, $[e_2,e_3]=-e_1$ with the metric $g$:
 \begin{gather}
\lambda_1(\theta^1)^2+\lambda_2(\theta^2)^2+(\theta^3)^2,\label{sl22a}\\
(\theta^1+\theta^3)^2+(\theta^2)^2+\lambda\bigr((\theta^1)^2-(\theta^3)^2\bigl),\label{sl22b}\\
(\theta^1)^2+2\theta^1\theta^2+2\theta^1\theta^3+(\theta^2)^2-(\theta^3)^2.\label{sl22c}
 \end{gather}
For form \eqref{sl22a} $\dim\mathfrak{s}=10$ corresponds to $\{\lambda_1=\lambda_2=-1\}$, while
there are three cases with $\dim\mathfrak{s}=4$: $\{\lambda_1=\lambda_2\}$, 
$\{\lambda_1=-1,\ \lambda_2\neq0,-1\}$, $\{\lambda_2=-1,\ \lambda_1\neq0,-1\}$.
For form \eqref{sl22b}, $\dim\mathfrak{s}=4$ corresponds to $\lambda=1$. All other cases have $\dim\mathfrak{s}=3$.

The $g$-selfadjoint operator $B^{-1}g$ on $\g$ is semi-simple for \eqref{sl22a}, 
has one $2\times2$ Jordan block for \eqref{sl22b} and is $3\times3$ Jordan block for \eqref{sl22c}. 
The multiplicity of non-defective eigenvalues leads to increase of $\dim\mathfrak{s}$.
 \end{remark}

\section{Kruchkovich's list: four-dimensional symmetry}\label{S2}

3D metrics with the isometry algebra of submaximal dimension 4 form an important class, 
derived in \cite{Krch} (among other local normal forms of metrics with nontrivial Killing vectors). 
Here we provide the complete list of such $\g$ with $\mathfrak{iso}(g)$ of dimension 4 in coordinate form from this reference:

 \begin{enumerate}
\item $g_1=k\,dx^2+2(2-c)e^{cx}\,dx\,dy+e^{2x}dz^2$ \quad ($c\ne2$)
\item $g_2=k\,dx^2+e^{2x}(2\,dx\,dy-dz^2)$
\item $g_3=k\,dx^2+e^{2x\,\sqrt{1-\omega^2}}\bigl(2\,dx\,dy-\omega^{-2}\cos^2(\omega x)\,dz^2\bigr)$
	\quad ($0<\omega\leq1$)
\item $g_4=\epsilon_1dx^2+dy^2+2x\,dydz+(x^2+\epsilon_2)dz^2$ \quad ($\epsilon_i=\pm1$)
\item $g_5=\epsilon_1dx^2+\epsilon_2 e^{2x} dy^2+2n e^x dydz+\epsilon_3dz^2$ \quad 
	($\epsilon_1,\epsilon_2=\pm1$; $\epsilon_3=\pm1\vee0$; $n^2\neq\epsilon_2\epsilon_3$)
\item $g_6=\epsilon\,dx^2+(\epsilon\cos^2x +m\sin^2x)dy^2 -2m\sin x\,dydz +m\,dz^2$ \quad ($\epsilon=\pm1$; 
	$m\neq0,\epsilon$)
\item $g_7=\epsilon\,dx^2 +dy^2 +\sin^2y\,dz^2$\quad ($\epsilon=\pm1$)
\item $g_8=\epsilon\,dx^2 +dy^2 +\sinh^2y\,dz^2$\quad ($\epsilon=\pm1$)
 \end{enumerate}

Metrics $g_1,g_2,g_3,g_7,g_8$ are conformally flat and so are not relevant for the current investigation.
Metric $g_4$ has isometry algebra $\s=\R\ltimes\mathfrak{heis}(3)$ and the action of $\s_0$ on $\s_1$ is via 
the operator $J$ with $J^2=-\epsilon_1\epsilon_2$
(these two algebras are also called the four-dimensional oscillator Lie algebra $\mathfrak{osc}(4)$
and the diamond Lie algebra $\mathfrak{osc}_{\mathrm{hyp}}(4)$).
Metrics $g_5,g_6$ have reductive symmetry algebras $\mathfrak{sl}(2)\oplus\R$ and $\mathfrak{so}(3)\oplus\R$, respectively.

Note that for $g_4$ the case $\epsilon_1=\epsilon_2=1$ corresponds to Riemannian signature, while the others to
the Lorentzian signature, yet the isotropy representation distinguishes the case $\epsilon_1=\epsilon_2=-1$
from the cases $\epsilon_1=-\epsilon_2=\pm1$. The two cases $\epsilon_1\epsilon_2=-1$ are equivalent 
by the transformation $(x,y,z)\mapsto(z,y+xz,-x)$.

Most inequalities above are due to normalization or nondegeneracy of $g$. The only difference is $m\neq\epsilon$ for $g_6$,
which is to exclude the case of constant curvature (vanishing Cotton tensor). 

Let us describe the symmetries 
for conformally non-flat cases.

\medskip

\underline{$g_4$}: The conformal and metric symmetries coincide and are given by:
 \begin{equation}\label{g4sym}
v_1=z\p_x+\tfrac12(\epsilon x^2-z^2)\p_y-\epsilon x\p_z,\
v_2=\p_x-z\p_y,\ v_3=\p_z,\ v_4=\p_y,
 \end{equation} 
where $\epsilon=\epsilon_1\epsilon_2$, which forms $\mathfrak{osc}(4)$ or $\mathfrak{osc}_{\text{hyp}}(4)$ 
with the structure relations
 \begin{equation}\label{g4sytr}
[v_1,v_2]=\epsilon\, v_3,\ [v_1,v_3]=-v_2,\ [v_2,v_3]=v_4.
 \end{equation} 

\underline{$g_5$}: The conformal and metric symmetries coincide and are given by:
 \begin{equation}\label{g5sym}
v_1=y\p_x-\Bigl(\tfrac12y^2+\frac{\epsilon_1\epsilon_3}{2(n^2-\epsilon_2\epsilon_3)}e^{-2x}\Bigr)\p_y
+\frac{n\epsilon_1}{n^2-\epsilon_2\epsilon_3}\,e^{x}\p_z,\
v_2=\p_x-y\p_y,\ v_3=\p_y,\ v_4=\p_z,
 \end{equation} 
which forms $\mathfrak{gl}(2)$ with the structure relations
 \begin{equation}\label{g5sytr}
[v_1,v_2]=v_1,\ [v_1,v_3]=v_2,\ [v_2,v_3]=v_3.
 \end{equation} 

\underline{$g_6$}: The conformal and metric symmetries coincide and are given by:
 \begin{equation}\label{g6sym}
v_1=\sin y\,\p_x-\tan x\cos y\,\p_y-\frac{\cos y}{\cos x}\,\p_z,\
v_2=\cos y\,\p_x+\tan x\sin y\,\p_y+\frac{\sin y}{\cos x}\,\p_z,\ v_3=\p_y,\ v_4=\p_z,
 \end{equation} 
which forms $\mathfrak{co}(3)$ with the structure relations
 \begin{equation}\label{g6sytr}
[v_1,v_2]=v_3,\ [v_2,v_3]=v_1,\ [v_3,v_1]=v_2.
 \end{equation}

\section{From conformal symmetries to isometries}\label{S3}

We have to consider only conformally non-flat metrics. Recall that a conformal structure 
is called essential if its conformal symmetry algebra does not preserve a metric in the conformal class.

 \begin{prop}\label{prop1}
For locally homogeneous 3D manifolds essential conformal structures are conformally flat. 
 \end{prop}
 
 \begin{proof}
The statement for Riemannian metrics holds in any dimension $\geq3$ without homogeneity assumption \cite{A}.
In Lorentzian signature, according to \cite[Theorem 1]{LMZ}, a conformally nonflat structure is either non-essential 
or a homogeneous plane wave.
However in 3D all plane waves are conformally flat. Indeed, in Rosen coordinates they have the form
$g=2dudv+a(u)dx^2$ and $a(u)^{-1}g$ is flat.
 \end{proof}

Thus for every homogeneous non-flat conformal structure $[g]$ there is a metric representative $g$ such that 
$\s=\mathfrak{conf}([g])=\mathfrak{iso}(g)$ and $3\leq\dim\s\leq4$. 
This $\s$ is an invariant of $[g]$. However if $\dim\s=4$ then $[g]$ can be realized in several ways through metric Lie algebras
(and thus $\g$ is not a conformal invariant).

 \begin{prop}\label{prop2}
In addition to the cases in the first table of Theorem \ref{Th1}, only the following metric Lie algebra has 4-dimensional
conformal symmetry: $\g=\mathfrak{sol}(2)\oplus\R$ with structure relation $[e_1,e_2]=e_2$, 
$\mathfrak{s}=\mathfrak{sl}(2)\oplus\R$ and the metric
 \begin{gather*}
(\theta^1)^2+\epsilon_1(\theta^2)^2+2\lambda\theta^2\theta^3+\epsilon_2(\theta^3)^2\quad
(\epsilon_i=\pm1, \lambda\neq0, \lambda^2\neq\epsilon_1\epsilon_2),\\
(\theta^1)^2+\epsilon(\theta^2)^2+2\theta^2\theta^3\quad (\epsilon=\pm1),\\
2\theta^1\theta^2+(\theta^2)^2+2\theta^2\theta^3+(\theta^3)^2.
 \end{gather*}
 \end{prop}

These metrics are conformally equivalent to metrics already noted in the first table of Theorem \ref{Th1}
as follows from the proof.
 
 \begin{proof}
We have a (locally) homogeneous manifold is $M=S/H$, where $S$ is a 4-dimensional Lie group and $H$
a 1-dimensional subgroup (a posteriori $H$ is closed, but this is not crucial for our argument). 

Let $v_o$ in $\g$ be the isotropy (stabilizer) of $o\in M$ (it generates $\h$).
A subalgebra $\g\subset\mathfrak{s}$ is annihilated by a covector $\omega\in\mathfrak{s}^*$.
Choosing a basis $e_i$ of $\mathfrak{s}$ and the dual coframe $\theta^i$ we write $\omega=\sum a_i\theta^i$,
and compute the Frobenius integrability condition $\omega\wedge d\omega=0$ using 
the Maurer-Cartan equations of $\s$ with the inequality $\omega(v_o)\neq0$ (complementarity to $v_o$
guarantees transitivity). These computations are made on case-by-case basis in the above specified coordinates/ basis/ coframe.

\smallskip

\underline{$g_4$}: 
The isotropy at $o=0$ is $v_o=v_1$, so any transitive subalgebra $\h$ should be complementary to $v_1$.
The subalgebra condition $\omega\wedge d\omega=0$ together with the Maurer-Cartan equations
translates into the system: $a_2^2\epsilon_1\epsilon_2+a_3^2=0$, $a_4=0$, $a_1\neq0$, where
$\epsilon=\epsilon_1\epsilon_2$ (recall $J^2=-\epsilon$). 

Thus, either (i) $\omega=\theta^1$ and $\g=\mathfrak{heis}(3)$ with the structure relation and the metric 
in the basis $e_1=v_2$, $e_2=v_3$, $e_3=v_4$ already as indicated in the first table of Theorem \ref{Th1}, or
(ii) $\epsilon=-1$ and $\omega=\theta^1+b(\theta^2\pm\theta^3)$, $b\neq0$, which corresponds to
$\g=\mathfrak{sol}(2)\oplus\R$. Without loss of generality we choose the ``$-$'' sign in $\omega$, and
let $\epsilon_1=1=-\epsilon_2$.
The structure relations are standard $[e_1,e_2]=e_2$ in the basis $e_1=v_1-v_3/b$, $e_2=v_2-v_3+v_4/b$, $e_3=v_4$.
We identify $e_i$ as left-invariant vector fields on $G$.
Passing to the right-invariant vector fields and the corresponding dual basis $\Theta^i$, after the change 
$\theta^1=-\Theta^1$, $\theta^2=b^{-1}\Theta^2+\tfrac12b^{-2}\Theta^1$, $\Theta^3=\theta^3-\tfrac12b^{-2}\Theta^1$, 
we get the required metric form $g_4=2\theta^1\theta^2+(\theta^2+\theta^3)^2$, 
together with the Maurer-Cartan equations $d\theta^2=-\theta^1\wedge\theta^2$,
which is the last normal form of the proposition.

\smallskip

\underline{$g_5$}: 
The isotropy at $o=0$ is $v_o=u-2n^2v_4$ with $u=2(n^2-\epsilon_2\epsilon_3)v_1+\epsilon_2\epsilon_3v_3\in\mathfrak{sl}(2)$
semi-simple for $\epsilon_3\neq0$ and null with respect to the Killing form for $\epsilon_3=0$.

The subalgebra and transversality conditions split into the following cases: 
(i) $\{a_1=a^2,a_2=ab,a_3=-\tfrac12\epsilon_1\epsilon_2b^2,a_4=0\}$ 
with $[a:b]\in\R P^1$, $b^2\neq4\epsilon_1\epsilon_3(n^2-\epsilon_2\epsilon_3)$;
(ii) $\{a_1=a_2=a_3=0,a_4=1\}$ with $n\neq0$.

The case (ii) corresponds to $\g=\mathfrak{sl}(2)$ and it enters the first table of Theorem \ref{Th1}:
they lead to the general diagonal case for $\epsilon_3\neq0$ and to the $2\times2$ Jordan block
(details of this computation are not important, as we'll revisit this case in the next section differently).

For the case (i) with $\epsilon_3\neq0$ we proceed as for $g_4$: pass to the right-invariant vector fields on $G$ and 
modify the corresponding dual basis $\Theta^i$ to get coframe $\theta^i$ in which 
the Maurer-Cartan equation is standard $d\theta^2=-\theta^1\wedge\theta^2$, while the metric
$g_5=\epsilon_1(\theta^1)^2+\epsilon_2(\theta^2)^2-2n\theta^2\theta^3+\epsilon_3(\theta^3)^2$, 
after sign rescaling and renumeration of constants, represents the first normal form of the proposition.

When $\epsilon_3=0$ the situation slightly changes. Non-degeneracy requires $n\neq0$ and we can 
rescale the coordinates/basis to achieve $n=1$.  We can also wlog let $\epsilon_1=1$. The same
approach gives the Maurer-Cartan equation is standard $d\theta^2=-\theta^1\wedge\theta^2$ and the metric
is expressed as $g_5=(\theta^1)^2+\epsilon(\theta^2)^2+2\theta^2\theta^3$, 
representing the middle normal form of the proposition.

\smallskip

\underline{$g_6$}: The only subalgebra here is $\g=\mathfrak{so}(3)$ corresponding to $\omega=\theta^4$.
The isotropy $v_o$ of point $o=0$ is $v_1+v_4$, which is transversal to $\g\subset\mathfrak{s}$ and this case
gives no new metric Lie algebras.
 \end{proof}

 \begin{remark}\label{Rk2}
Our approach is based on classification of \cite{Krch}, yet it is compatible with other independent classifications.
For instance, in the metric classification of \cite{CFZ} many cases are conformally flat. Those with $\g=\mathfrak{sol}(2)\oplus\R$
all have 4D conformal symmetry, while for the other semi-direct products 
it only suffices to check the non-vanishing of the Cotton tensor, which is straightforward in metric Lie algebra $(\g,g)$.
 \end{remark}

\section{The proof of the classification}\label{S4}

Now we prove Theorem \ref{Th1}. 
Due to Proposition \ref{prop1} a homogeneous conformal structure in 3D with nonzero Cotton tensor $C$ can be 
locally represented by a homogeneous metric structure, which has symmetry dimension 3 or 4.
The case $\dim\mathfrak{s}=4$ was considered in Section \ref{S2} with finer details in Proposition \ref{prop2}.

Thus it remains to discuss simply transitive cases $\mathfrak{s}=\g$, i.e.\ classification of 3D metric Lie algebras $(\g,g)$
up to automorphisms of $\g$ in this class. Let us first consider simple Lie algebras.

For $\g=\mathfrak{so}(3)$ the Killing form $B$ is negative definite, hence the pair $(B,g)$ can be simultaneously diagonalized.
Conformally flat case $C=0$ corresponds to 3-multiple spectrum of $B^{-1}g$, while two equal eigenvalues yield 4D symmetry.
Indeed, a one-dimensional extension of $\g$ splits by Whitehead's lemma, so $\s=\g\oplus\R$.
The isotropy $\h$ sits diagonally and hence acts by inner derivations.
In a basis $e_i$ of $\g$, the equation $L_vg=0$ for $v=b^ie_i$, $g=\sum\lambda_j(\theta^j)^2$ 
are easily solved for the data $(b^i,\lambda_j)$ confirming the claim. 

For $\g=\mathfrak{sl}(2)$ the Killing form is not sign-definite, so in addition to the diagonalizable case, there are
possibilities for the Jordan blocks that we explained in Remark \ref{Rk1}. This gives the normal forms of 
the metric Lie algebras $(\g,g)$ as for the classical normal forms of pencils of quadrics. 
Then the above method to single out cases with $\dim\mathfrak{s}=10$ and
$\dim\mathfrak{s}=4$ applies through a direct computation for each normal form.

The Heisenberg algebra $\mathfrak{heis}(3)$ has 6-dimensional derivation algebra
$\mathfrak{gl}(2)\ltimes\mathfrak{heis}(3)/\mathfrak{z}(\mathfrak{heis}(3))$. Together with homothety for $g$ it leaves 
no continuous parameters for the normal form of $g$. The only discrete parameters are the signature and whether
the commutator $e_3=[e_1,e_2]$ is $g$-null. If it is not we get the normal form of Theorem \ref{Th1}, if null then $C=0$.

The Lie algebra $\mathfrak{sol}(2)\oplus\R$ given by $[e_1,e_2]=e_2$ also has 6-dimensional derivation algebra, but here are
several cases branched due to nondegeneracy of restriction of $g$ to the commutator $[\g,\g]$ spanned by $e_2$,
to the center $\mathfrak{z}(\g)$ spanned by $e_3$ and to their direct sum $\langle e_2,e_3\rangle$. 
If all these restrictions are nondegenerate, we get the first normal form of Proposition \ref{prop2}. 
If $g(e_3,e_3)=0$ but the other restrictions are nondegenerate, we get the second normal form of Proposition \ref{prop2}. 
If $g(e_2,e_2)=0$ but $g(e_2,e_3)\neq0$ then $C=0$.
When the restriction $g|_{\langle e_2,e_3\rangle}$ is degenerate but $C\neq0$, we get the last normal form of Proposition \ref{prop2}. 
Thus this case does not contribute to the lists of Theorem \ref{Th1}.

The Abelian Lie algebra $\g$ has only flat metrics $g$: $C=0$.

The other 3D Lie algebras have the type $\R\ltimes_A\R^2$ for a nondegenerate $2\times2$ matrix $A$ defined up to scale.
The elliptic case $A=\begin{pmatrix}\mu&1\\-1&\mu\end{pmatrix}$, with the partial case $\mu=0$ corresponding to 
the Euclidean motion algebra $\mathfrak{e}(2)$, has coframe freedom $\theta^1\mapsto\theta^1$, 
$\theta^2\mapsto c_1\theta^2+c_2\theta^3+b_1\theta^1$, $\theta^3\mapsto -c_2\theta^2+c_1\theta^3+b_2\theta^1$. 
This brings the metric to one of the two canonical forms as in the second table of Theorem \ref{Th1} depending on
whether the restriction of $g$ to the commutator $[\g,\g]$ is nondegenerate or of rank 1.

The hyperbolic case $A=\begin{pmatrix}1&0\\0&\mu\end{pmatrix}$, with the partial case 
$\mu=-1$ corresponding to the Minkowski motion algebra $\mathfrak{e}(1,1)$, has coframe freedom 
$\theta^1\mapsto\theta^1$, $\theta^2\mapsto c_1\theta^2+b_1\theta^1$, $\theta^3\mapsto c_2\theta^3+b_2\theta^1$
if $\mu\neq1$. 
This brings the metric to the canonical forms as in the second table of Theorem \ref{Th1} depending on
whether the restriction of $g$ to the commutator $[\g,\g]$ is nondegenerate or of rank 1 and whether the restriction
of $g$ to the eigendirections $e_2$, $e_3$ is null or not. 
In the special case $\mu=1$ the derivation algebra increases to 6-dimensional, so the normal form of $g$ contains no
continuous parameters but all these cases are conformally flat.

Finally, the parabolic case $A=\begin{pmatrix}1&1\\0&1\end{pmatrix}$ 
has coframe freedom
$\theta^1\mapsto\theta^1$, $\theta^2\mapsto c_1\theta^2+c_2\theta^3+b_1\theta^1$, $\theta^3\mapsto c_1\theta^3+b_2\theta^1$. 
This brings the metric to one of the canonical forms as in the second table of Theorem \ref{Th1} depending on
the restrictions of $g$ similar to the above. \hfill\qed 

\medskip

An alternative approach to detect whether a metric Lie algebra has 4-dimensional isometry group is to use the
criteria in \cite{Krch2}, which is formulated in terms of Ricci tensor and hence is algebraic in terms of $(\g,g)$. 
If $C\neq0$ then by Proposition \ref{prop1} this gives precisely the criterion for $\dim\mathfrak{s}=4$.

 \begin{remark}
A related problem is to classify globally conformal homogeneous 3D manifolds according to their groups.
As the examples of flat $\R^3$ with the automorphism group $CO(3)\ltimes\R^3$ and 
constant curvature $\mathbb{S}^3$ with with the automorphism group $SO(1,4)$ show, 
the vanishing of the Cotton tensor $C=0$ implies $\dim\mathfrak{s}=10$ but not necessary $\dim\op{Aut}(M,[g])=10$.
Other examples of this behavior are discussed in \cite{CFZ}. 
For each of the models we indicate in Theorem \ref{Th1} there is a metric group realization with 
the conformal automorphism group of dimension $\dim\mathfrak{s}$.
 \end{remark}

\bigskip

{\bf Acknowledgment.} 
I am thankful to Wijnand Steneker and Henrik Winther for helpful discussions on related topics.
This research was supported by the UiT Aurora project MASCOT, TFS project Lie-St\o rmer Center and 
NFR project MatNorVeg.
No AI tools were used in derivation of the presented results.


\end{document}